\documentclass[11pt]{article}
\usepackage[T1]{fontenc}
\usepackage{lmodern,amsmath,amssymb,amsthm,microtype}
\usepackage[width=169mm,height=235mm,footskip=28pt]{geometry}
\usepackage[colorlinks=true,linkcolor=blue,citecolor=blue,urlcolor=black,bookmarksnumbered]{hyperref}
\hypersetup{pdftitle={On the Turan numbers of tight cycles},pdfkeywords={extremal hypergraph theory, tight cycles, Turan numbers}}
\newtheorem{theorem}{Theorem}[section]
\newtheorem{lemma}[theorem]{Lemma}
\newtheorem{claim}[theorem]{Claim}
\DeclareMathOperator{\ex}{ex}
\DeclareMathOperator{\avd}{avd}
\newcommand{\uu}{\mathbf u}
\newcommand{\ee}{\mathbf e}
\newcommand{\cW}{\mathcal W}
\newcommand{\cR}{\mathcal R}
\newcommand{\norm}[1]{\lVert#1\rVert}
\allowdisplaybreaks[1]
\numberwithin{equation}{section}

\title{\large{\bfseries On the Tur\'an numbers of tight cycles}}

\author{
  Chunqiu Fang \thanks{School of Computer Science and Technology, Dongguan University of Technology, Dongguan, Guangdong, 523808, China. Email: \texttt{fcq15@tsinghua.org.cn}.}}

\date{}

\begin{document}

\maketitle
\begin{abstract}
For an $r$-uniform hypergraph $F$, the Tur\'an number $\ex(n,F)$ is the maximum number of edges in an $n$-vertex $r$-uniform hypergraph containing no copy of $F$. The tight cycle $C_\ell^{(r)}$ consists of $\ell>r$ cyclically ordered vertices, with an edge for each block of $r$ consecutive vertices. Conlon conjectured that for every $r\ge3$ there is a constant $c=c(r)>0$ such that $\ex(n,C_{rk}^{(r)})=O(n^{r-1+c/k})$ for all $k\ge2$. We prove that $\ex(n,C_{rk}^{(r)})=O\big(n^{\,r-1+\frac{c_r\log k}{k}}\big)$, where $c_r=2(r-1)^2/r$.

\end{abstract}

\section{Introduction}

For a graph $F$, let $\ex(n,F)$ denote the maximum number of edges in an $n$-vertex graph containing no copy of $F$. A classical theorem of Bondy and Simonovits~\cite{BS} states that $\ex(n,C_{2k})=O(n^{1+1/k})$ for every $k\ge2$. The exponent is best possible for $k=2,3,5$. Indeed, for each such $k$ and every prime power $q$, Wenger's construction~\cite{Wenger}, in Conlon's geometric formulation~\cite{Conlon}, produces a $C_{2k}$-free bipartite graph with $q^k$ vertices in each part and $q^{k+1}$ edges.

Several authors have improved the dependence of the implicit constant on $k$. Verstra\"ete~\cite{Verstraete} showed that every $n$-vertex graph with at least $8(k-1)n^{1+1/k}$ edges contains a $C_{2k}$. Pikhurko~\cite{Pikhurko} proved that $\ex(n,C_{2k})\le (k-1)n^{1+1/k}+16(k-1)n$. Bukh and Jiang~\cite{BJ,BJerr} showed that $\limsup_{n\to\infty}\ex(n,C_{2k})/n^{1+1/k}\le 80\sqrt{k}\log k$, and He~\cite{He} reduced this bound to $O(\sqrt{k\log k})$.

We consider the analogous problem for tight cycles in uniform hypergraphs. For a family $\mathcal F$ of $r$-uniform hypergraphs, let $\ex(n,\mathcal F)$ be the maximum number of edges in an $n$-vertex $r$-uniform hypergraph containing no copy of any member of $\mathcal F$. As usual, $\ex(n,F)=\ex(n,\{F\})$. The \emph{tight cycle} $C_\ell^{(r)}$ of length $\ell>r$ has vertices $v_1,\ldots,v_\ell$ and edges $e_i=\{v_i,\ldots,v_{i+r-1}\}$ for $1\le i\le\ell$, with indices taken modulo $\ell$.

Just as a cycle in a graph is bipartite if and only if its length is even, $C_\ell^{(r)}$ is $r$-partite if and only if $r\mid\ell$. Indeed, in any $r$-partition, $v_i$ and $v_{i+r}$ lie in the same part, since $e_i$ and $e_{i+1}$ share $r-1$ vertices. The first $r$ vertices lie in distinct parts, so the cyclic sequence of parts has least period $r$. Conversely, if $r\mid\ell$, the residue classes of the indices modulo $r$ define an $r$-partition.

If $r\nmid\ell$, the balanced complete $r$-partite $r$-uniform hypergraph contains no $C_\ell^{(r)}$, so $\ex(n,C_\ell^{(r)})=\Theta_r(n^r)$. We therefore restrict our attention to lengths $\ell=rk$ with $k\ge2$, since only then can $\ex(n,C_\ell^{(r)})$ be $o(n^r)$.
In the dense case, Allen, B\"ottcher, Cooley and Mycroft~\cite{ABCM} proved that for fixed $\alpha,\epsilon>0$ with $\alpha+\epsilon\le1$, every sufficiently large $n$-vertex $r$-uniform hypergraph with at least $(\alpha+\epsilon)\binom nr$ edges contains a tight cycle of every length $\ell$ with $r\mid\ell$ and $r<\ell\le\alpha n$.

In the sparse case, a first question is how many edges force a tight cycle of \emph{some} length. Let $\mathcal C^{(r)}$ denote the family of all $r$-uniform tight cycles. The full $r$-star consists of all $r$-sets containing a fixed vertex. It has $\binom{n-1}{r-1}$ edges and contains no tight cycle. S\'os and Verstra\"ete independently asked whether the full star is extremal. Huang and Ma~\cite{HM} answered this question in the negative. By modifying the full star, they showed that for every $r\ge3$ there is a constant $\varepsilon_r>0$ such that $\ex(n,\mathcal C^{(r)})\ge(1+\varepsilon_r)\binom{n-1}{r-1}$ for all sufficiently large $n$. For $r=3$, their construction shows that $\ex(n,\mathcal C^{(3)})\ge\tfrac65\binom{n-1}{2}-O(n)$.
Janzer~\cite{Janzer} subsequently proved that $\ex(n,\mathcal C^{(r)})=\Omega(n^{r-1}\log n/\log\log n)$ for every $r\ge3$. In the other direction, Sudakov and Tomon~\cite{ST} proved that $\ex(n,\mathcal C^{(r)})\le n^{r-1}\exp(O(\sqrt{\log n}))$. Letzter~\cite{Letzter} improved this upper bound to $O(n^{r-1}(\log n)^5)$.

Forbidding a tight cycle of a single \emph{prescribed} length allows polynomially more edges. For fixed $r\ge3$ and $k\ge2$, the standard deletion argument (see, e.g.,~\cite{ABCM}) shows that
\begin{equation}\label{eq:lower}
 \ex(n,C_{rk}^{(r)})=\Omega\bigl(n^{r-1+(r-1)/(rk-1)}\bigr).
\end{equation}
Indeed, choose each $r$-subset of an $n$-vertex set independently with probability $p=c n^{-1+(r-1)/(rk-1)}$. For $c=c(r,k)>0$ sufficiently small and $n$ sufficiently large, the expected number of copies of $C_{rk}^{(r)}$ is at most $n^{rk}p^{rk}<\tfrac12\binom nr p$. Thus for some choice of the edges, deleting one edge from each copy leaves at least $\tfrac12\binom nr p$ edges.

For odd $r\ge3$, the exponent in \eqref{eq:lower} can be increased by a positive constant depending on $r$ and $k$. Conlon, Lee and Sidorenko~\cite{CLS} proved that the deletion bound admits a polynomial improvement for every non-Sidorenko hypergraph. They also showed that no $3$-uniform tight cycle is Sidorenko. Conlon, Lee and Versteegen~\cite{CLV} extended the latter result to all odd $r\ge3$. In the other direction, Verstra\"ete proved that $\ex(n,C_{24}^{(3)})=O(n^{5/2})$ (unpublished; see~\cite[p.~9664]{ST}).

For fixed $r$, the exponent in \eqref{eq:lower} exceeds $r-1$ by a term of order $1/k$. Conlon conjectured that this is the correct order: for every $r\ge3$ there is a constant $c=c(r)>0$ such that, for all $k\ge2$,
\[
 \ex(n,C_{rk}^{(r)})=O\bigl(n^{r-1+\frac{c}{k}}\bigr).
\]
The case $r=3$ appears in the problem list of Mubayi, Pikhurko and Sudakov~\cite[Problem~23]{MPS}. For the general conjecture, see Sudakov and Tomon~\cite[Conjecture~1]{ST} and Letzter~\cite[Question~7]{Letzter}. We prove the following bound. All logarithms are natural.

\begin{theorem}\label{th:main}
Let $r\ge3$ and $k\ge2$ be integers. Then
\[
 \ex(n,C_{rk}^{(r)})=O\left(n^{\,r-1+\frac{c_r\log k}{k}}\right),
\]
where $c_r=2(r-1)^2/r$.
\end{theorem}

In particular, $\ex(n,C_{3k}^{(3)})=O(n^{2+8\log k/(3k)})$. For fixed $r$, the excess over $r-1$ in our exponent is of order $\frac{\log k}{k}$, compared with the conjectured order $1/k$. All asymptotic estimates in $n$ are for fixed $r$ and $k$.

\medskip\noindent\textit{Outline of the proof.} Suppose that $k\ge2r-2$. In a graph, two internally disjoint paths of length $k$ with the same ends form a cycle of length $2k$. For a tight path, each end is an ordered $(r-1)$-tuple, and reversing the path reverses the order within both tuples. We therefore seek a path from $\mathbf{x}$ to $\mathbf{y}$ and a path from $\mathbf{y}$ to $\mathbf{x}$ that meet only at their ends and have total length $rk$.

Arrange the vertices of an edge in cyclic order. A \emph{step} shifts a block of $r-1$ consecutive vertices forward by one position. A \emph{jump} of length $h$, where $1\le h<r$, consists of $h$ steps along the same edge. The \emph{reverse jump} returns to the original block by taking the remaining $r-h$ steps in the same direction.

A \emph{witness} from $\mathbf{x}$ to $\mathbf{z}$ consists of a tight path and a sequence of jumps from $\mathbf{x}$ to $\mathbf{z}$. They have the same length but may use different edges. In this outline we consider only witnesses with $m=\lfloor k/2\rfloor$ jumps. Suppose we have witnesses of lengths $t$ and $t'$ from $\mathbf{x}$ and $\mathbf{y}$, respectively, to a common tuple $\mathbf{z}$. Following the first path and then reversing the jumps of the second witness, last jump first, produces a walk of length $t+rm-t'$ from $\mathbf{x}$ to $\mathbf{y}$. Interchanging the witnesses produces a walk of length $t'+rm-t$ in the opposite direction. Their lengths sum to $2rm$, independently of $t$ and $t'$. For even $k$ this is $rk$; for odd $k$ we insert $r$ extra steps in one walk.

This construction controls the lengths but need not produce paths: two consecutive steps along the same edge repeat a vertex. The key is to reverse the jumps \emph{in distribution}. A random pair of witnesses with a common terminal tuple induces a joint law on their initial tuples. We construct the two walks separately. At each step following the initial path, we resample an edge conditional on the initial and current tuples. The ordered pair of ends of the first walk then has the same law as that of the second with the two ends interchanged. We can thus couple the walks so that each starts where the other ends.

After coupling, the two initial paths need no longer end at the same tuple. A coloring separates the vertices outside their respective terminal tuples. By bounding the probability of a repeated vertex or an unwanted intersection at each resampling step, we show that with positive probability the two walks are paths meeting only at their ends.

In Section~\ref{sec:reach} we find a subhypergraph in which every initial tuple of a prescribed type can reach a set of large measure, even after certain edge deletions (Lemma~\ref{lem:expand}). In Section~\ref{sec:join} we use this expansion property to construct the cycle (Lemma~\ref{lem:join}). We conclude by choosing the parameters and treating the remaining values of $k$.

\section{An expansion lemma}\label{sec:reach}

We may restrict attention to $r$-partite hypergraphs. Indeed, if we color the vertices independently and uniformly with $r$ colors, each edge meets all $r$ color classes with probability $r!/r^r$. Thus some $r$-partite subhypergraph contains at least this proportion of the edges.

We identify a hypergraph with its edge set. For each positive integer $t$, let $[t]=\{1,\ldots,t\}$, and let $[0]=\varnothing$. Let $G$ be a nonempty $r$-partite $r$-uniform hypergraph with ordered vertex classes $V_1,\ldots,V_r$. We read part indices modulo $r$. For $e\in G$ and $i\in[r]$, let $v_i(e)$ denote the unique vertex of $e$ in $V_i$.

The \emph{shadow of type $i$} of an edge $e$ is the ordered tuple $\partial_i(e)=(v_{i+1}(e),\ldots,v_{i+r-1}(e))$. Thus we omit the vertex in $V_i$ and list the others in cyclic order, starting in $V_{i+1}$. We denote shadows by boldface letters such as $\mathbf{x},\mathbf{y},\mathbf{z}$ and identify them with their vertex sets in expressions such as $\mathbf{z}\subseteq e$.

For $H\subseteq G$, let $\partial_i(H)=\{\partial_i(e):e\in H\}$. The \emph{degree} of a shadow $\mathbf{z}\in\partial_i(G)$ in $H$ is $d_H(\mathbf{z})=|\{e\in H:\mathbf{z}\subseteq e\}|$. For nonempty $H$, let $\avd_i(H)$ denote the \emph{average degree} of the shadows in $\partial_i(H)$. Since each edge of $H$ contains exactly one such shadow,
\[
 \avd_i(H)=\frac{1}{|\partial_i(H)|}\sum_{\mathbf{z}\in\partial_i(H)}d_H(\mathbf{z})=\frac{|H|}{|\partial_i(H)|}.
\]
Let $\avd_{\min}(H)=\min_{i\in[r]}\avd_i(H)$ be the smallest of these $r$ averages.

Let $G_0$ be a nonempty subhypergraph of $G$. For $i\in[r]$, let $\mu_i$ denote the distribution of $\partial_i(e)$ when $e$ is chosen uniformly at random from $G_0$. Thus $\mu_i(\mathbf{z})=d_{G_0}(\mathbf{z})/|G_0|$ for $\mathbf{z}\in\partial_i(G_0)$. More generally, if $\cR\subseteq\partial_i(G_0)$, then $|G_0|\mu_i(\cR)$ counts the edges $e\in G_0$ with $\partial_i(e)\in\cR$.

A \emph{tight walk} of length $t\ge1$ is a sequence of $t+r-1$ vertices in which every $r$ consecutive vertices form an edge. A tight walk with no repeated vertex is a \emph{tight path}. We consider only walks that visit the parts in cyclic order, starting in any part. The first and last $r-1$ vertices, taken in order, form the \emph{initial shadow} and the \emph{terminal shadow}, respectively. These are the \emph{ends} of the walk. A single shadow is both a walk and a path of length zero.

Suppose that a tight walk ends at $\partial_i(e)$ for some $e\in G_0$. A \emph{step along $e$} appends $v_i(e)$ to the walk. This increases its length by one and changes its terminal shadow from $\partial_i(e)$ to $\partial_{i+1}(e)$:
\[
 \partial_i(e)=(v_{i+1}(e),\ldots,v_{i+r-1}(e))
 \quad\xrightarrow{e}\quad
 (v_{i+2}(e),\ldots,v_{i+r-1}(e),v_i(e))=\partial_{i+1}(e).
\]
We call $v_i(e)$ the \emph{entering vertex} and $v_{i+1}(e)$ the \emph{departing vertex} of this step. The departing vertex leaves the shadow, not the walk. A step extends a tight path to a longer path precisely when the entering vertex has not appeared on the path.

For distinct $i,j\in[r]$, a \emph{jump} $\partial_i(e)\xrightarrow{e}\partial_j(e)$ consists of consecutive steps along $e$, starting at $\partial_i(e)$ and stopping when the terminal shadow first equals $\partial_j(e)$. Its \emph{length} $h(i,j)$ is the number of steps, that is, the unique integer in $\{1,\ldots,r-1\}$ congruent to $j-i$ modulo $r$. A jump of length one is a step. The \emph{reverse jump} $\partial_j(e)\xrightarrow{e}\partial_i(e)$ continues in the same direction, so $h(j,i)=r-h(i,j)$.

\begin{samepage}
For example, let $r=3$ and $e=\{u,v,w\}$ with $u\in V_1$, $v\in V_2$ and $w\in V_3$. The jump $(v,w)\xrightarrow{e}(u,v)$ consists of the two steps $(v,w)\xrightarrow{e}(w,u)\xrightarrow{e}(u,v)$, whereas the reverse jump $(u,v)\xrightarrow{e}(v,w)$ is a single step. The two-step jump traces the walk $v,w,u,v$, which is not a path. More generally, the second step of any jump of length at least two repeats the departing vertex of the first step.
\end{samepage}

\begin{samepage}
For an integer $q\ge0$, a \emph{type sequence} $\sigma=(i_0,\ldots,i_q)$ records the initial type $i_0$ and the type $i_b$ after each jump $b\in[q]$. Its entries lie in $[r]$, and consecutive entries are distinct. A \emph{sequence of jumps along $\sigma$} in $H\subseteq G_0$ has the form
\[
 \mathbf{z}_0\xrightarrow{e_1}\mathbf{z}_1\xrightarrow{e_2}\cdots\xrightarrow{e_q}\mathbf{z}_q
\]
where $e_b\in H$, $\partial_{i_{b-1}}(e_b)=\mathbf{z}_{b-1}$ and $\partial_{i_b}(e_b)=\mathbf{z}_b$ for every $b\in[q]$. The edges need not be distinct. The type sequence determines both the number $q$ of jumps and their total length $\ell(\sigma)=\sum_{b=1}^q h(i_{b-1},i_b)$.
\end{samepage}

Let $\mathbf{x}\in\partial_{i_0}(H)$ and $\mathbf{z}\in\partial_{i_q}(H)$. We say that $\mathbf{z}$ is \emph{reachable} from $\mathbf{x}$ \emph{along $\sigma$} in $H$ if two conditions hold: a sequence of jumps along $\sigma$ leads from $\mathbf{x}$ to $\mathbf{z}$ in $H$, and a tight path of length $\ell(\sigma)$ leads from $\mathbf{x}$ to $\mathbf{z}$ in $H$. Together, the jump sequence and the path form a \emph{witness} along $\sigma$. Only the ends and the length must agree; the edges and intermediate shadows may differ. For $q=0$, only $\mathbf{x}$ is reachable, and both walks consist of $\mathbf{x}$ alone.

In Section~\ref{sec:join} we shall delete edges that carry too much mass at a given jump and then remove edges containing shadows of small positive degree. We need a lower bound on the measure of the shadows still reachable after these deletions.

\begin{samepage}
Let $m\ge1$ be an integer, $\beta>0$ and $0<\rho\le1$. We say that $G_0$ has the \emph{$(m,\beta,\rho)$-expansion property} if the following holds. Let $H$ be any nonempty subhypergraph of $G_0$ such that
\begin{equation}\label{eq:regular}
 d_H(\mathbf{z})\ge\rho\avd_i(G_0) \qquad\text{for every }i\in[r]\text{ and every }\mathbf{z}\in\partial_i(H).
\end{equation}
Then for each $\mathbf{x}\in\partial_1(H)$ there is a type sequence $\sigma=(1,i_1,\ldots,i_m)$ such that
\begin{equation}\label{eq:coverage}
 \mu_{i_m}(\cR)\ge \frac{\beta}{\avd_{\min}(G_0)},
\end{equation}
where $\cR$ is the set of all shadows reachable from $\mathbf{x}$ along $\sigma$ in $H$.
\end{samepage}

The sequence $\sigma$ may depend on $H$ and $\mathbf{x}$, but it is the same for all $\mathbf{z}\in\cR$. The witnesses lie in $H$, whereas both $\avd_i(G_0)$ and $\mu_i$ refer to $G_0$. In particular, \eqref{eq:coverage} counts edges of $G_0$: at least $\beta|G_0|/\avd_{\min}(G_0)$ of them have their shadow of type $i_m$ in $\cR$.

For $k\ge2r-2$, let $m=\lfloor k/2\rfloor$, $s=m-r+1$ and $\gamma=(r-1)/r$. In the proof of the next lemma we use $r-1$ single steps to replace all vertices of the initial shadow with new vertices. This leaves $s$ jumps to ensure \eqref{eq:coverage}.

\begin{lemma}[Expansion lemma]\label{lem:expand}
Let $r\ge3$, $k\ge2r-2$, $0<\delta<1/r$ and $\alpha=1-r\delta$. Suppose that at least one of the following inequalities holds:
\begin{align}
 \alpha(1-\delta)^s &\le\delta,\label{eq:plain}\\
 \gamma\left(\log\frac{2\alpha}{\delta}+\alpha-\frac{\delta}{2}\right)&\le s\delta.\label{eq:weighted}
\end{align}
Then for every $d_0,\beta>0$ and $0<\rho\le1$ there is a constant $c_*>0$ such that every $r$-partite $r$-uniform hypergraph $G$ on $n$ vertices with at least $c_* n^{(r-1)/(1-\delta)}$ edges contains a nonempty subhypergraph $G_0$ with $\avd_{\min}(G_0)\ge d_0$ and, for some ordering of its parts, the $(m,\beta,\rho)$-expansion property.
\end{lemma}

We first sketch the argument leading to \eqref{eq:plain}. Choose a nonempty $G_0\subseteq G$ maximizing $\avd_{\min}(G_0)/|G_0|^\delta$, and let $\emptyset\ne H\subseteq G_0$ satisfy \eqref{eq:regular}. For $\emptyset\ne S\subseteq H$, choose $j$ with $\avd_j(S)=\avd_{\min}(S)$. By the choice of $G_0$,
\[
 \frac{\avd_j(G_0)}{\avd_j(S)}\ge \left(\frac{|G_0|}{|S|}\right)^\delta.
\]
By \eqref{eq:regular}, at least $\rho\avd_j(G_0)|\partial_j(S)|\ge\rho |S|(|G_0|/|S|)^\delta$ edges of $H$ have their shadow of type $j$ in $\partial_j(S)$. There are two obstacles to extending a witness this way: $j$ may be the current type, and a step may repeat a vertex of the path.

Lemma~\ref{lem:jump} resolves both difficulties. In the unweighted case, its conclusion takes the following form. Fix $\mathbf{x}\in\partial_1(H)$ and a type sequence $\sigma$ from $1$ to $i$ with fewer than $m$ jumps. Let $t$ be the number of edges of $H$ whose shadow of type $i$ is reachable from $\mathbf{x}$ along $\sigma$. For $j\ne i$, let $t_j$ be the corresponding count after appending $j$ to $\sigma$. If $t>0$ and $c_*$ is sufficiently large, then $t_j\ge ct(|G_0|/t)^\delta$ for some $j\ne i$, where $c=c(r,k,\delta,\rho)>0$. Hence
\[
 \log\frac{|G_0|}{t_j}\le (1-\delta)\log\frac{|G_0|}{t}+O(1).
\]
Iterating this inequality over the last $s$ jumps accounts for the factor $(1-\delta)^s$ in \eqref{eq:plain}.

For long cycles we refine the estimate by assigning a weight $1+p_i^*-p_j^*$ to each jump from $i$ to $j$, where $\mathbf{p}^*$ is a probability vector chosen below. The differences telescope, so the total weight of the last $s$ jumps is at least $s$ if they start at a type with maximum coordinate in $\mathbf{p}^*$.

We treat both cases together, taking $a=0$ for \eqref{eq:plain} and $a=1/(2\gamma)$ for \eqref{eq:weighted}. If both inequalities hold, either choice suffices. Fix $G$ as in Lemma~\ref{lem:expand}, with $c_*>1$ sufficiently large. All implicit constants in this section depend only on $r,k,\delta$ and $\rho$.

Let $\Delta_{r-1}$ be the simplex of probability vectors $\mathbf{p}=(p_1,\ldots,p_r)$ on $[r]$. Denote its center by $\uu=(1/r,\ldots,1/r)$ and its vertices by $\ee_1,\ldots,\ee_r$. For $\mathbf{p}\in\Delta_{r-1}$, let
\[
 g(\mathbf{p})=1-a\norm{\mathbf{p}-\uu}^2.
\]
Here $\norm{\cdot}$ denotes the Euclidean norm. Let $\theta=1-a\gamma\ge1/2$. Since $\norm{\mathbf{p}-\uu}^2\le\gamma$, we have $\theta\le g(\mathbf{p})\le1$.

For each nonempty $S\subseteq G$ and $\mathbf{p}\in\Delta_{r-1}$, let
\[
 \varphi_S(\mathbf{p})=\sum_{i=1}^r p_i\log \avd_i(S)-\delta g(\mathbf{p})\log |S|,\qquad
 \varphi(S)=\min_{\mathbf{p}\in\Delta_{r-1}}\varphi_S(\mathbf{p}).
\]
When $a=0$, this is precisely the quantity from the sketch on a logarithmic scale: $\varphi(S)=\log(\avd_{\min}(S)/|S|^\delta)$. When $a>0$, the quadratic term penalizes deviations from $\uu$.

Choose a nonempty $G_0\subseteq G$ maximizing $\varphi(G_0)$, and let $\mathbf{p}^*=(p_1^*,\ldots,p_r^*)$ minimize $\varphi_{G_0}$ on $\Delta_{r-1}$. Let $\lambda=\log |G_0|$ and $d_*=\exp\varphi(G_0)$. Since $|\partial_i(G)|\le n^{r-1}$ for each $i$ and $g(\mathbf{p})\le1$ for every $\mathbf{p}\in\Delta_{r-1}$,
\[
 d_*\ge\exp\varphi(G)\ge\frac{|G|^{1-\delta}}{n^{r-1}}\ge c_*^{1-\delta}.
\]

For $0\le\xi\le1$ and $\mathbf{p}\in\Delta_{r-1}$, let
\[
 q_\xi(\mathbf{p})=\xi g(\mathbf{p})+a\norm{\mathbf{p}-\mathbf{p}^*}^2.
\]
The next claim compares the average shadow degrees in $G_0$ and its subhypergraphs. When $a=0$, choosing $\mathbf{p}=\ee_j$ for a type $j$ with $\avd_j(S)=\avd_{\min}(S)$ and $\xi=\log(|G_0|/|S|)/\lambda$ in \eqref{eq:critical} recovers the estimate in the sketch.

\begin{claim}\label{cl:critical}
For every $\mathbf{p}\in\Delta_{r-1}$,
\begin{equation}\label{eq:tangent}
 \sum_{i=1}^r p_i\log \avd_i(G_0)\ge\log d_*+\delta \lambda q_1(\mathbf{p}).
\end{equation}
Now suppose that $0\le\xi\le1$, $\emptyset\ne S\subseteq G_0$ and $|S|\le |G_0|^{1-\xi}$. If $\mathbf{p}$ minimizes $\varphi_S$ on $\Delta_{r-1}$, then
\begin{equation}\label{eq:critical}
 \sum_{i=1}^r p_i\log\frac{\avd_i(G_0)}{\avd_i(S)}\ge\delta \lambda q_\xi(\mathbf{p}).
\end{equation}
\end{claim}

\begin{proof}
Fix $\mathbf{p}\in\Delta_{r-1}$. The polynomial $\varphi_{G_0}(\mathbf{p}^*+t(\mathbf{p}-\mathbf{p}^*))$ has degree at most two in $t$. By the choice of $\mathbf{p}^*$, its minimum on $[0,1]$ occurs at $t=0$, so its linear coefficient is nonnegative. The coefficient of $t^2$ is $a\delta\lambda\norm{\mathbf{p}-\mathbf{p}^*}^2$. Evaluating at $t=1$, we find that
\[
 \varphi_{G_0}(\mathbf{p})\ge\varphi_{G_0}(\mathbf{p}^*)+a\delta\lambda\norm{\mathbf{p}-\mathbf{p}^*}^2
 =\log d_*+a\delta\lambda\norm{\mathbf{p}-\mathbf{p}^*}^2,
\]
which is equivalent to \eqref{eq:tangent}. If $\mathbf{p}$ minimizes $\varphi_S$, then $\varphi_S(\mathbf{p})=\varphi(S)\le\varphi(G_0)$ by the choice of $G_0$. Hence
\[
 \sum_{i=1}^r p_i\log \avd_i(S)=\varphi(S)+\delta g(\mathbf{p})\log |S|
 \le\log d_*+\delta \lambda(1-\xi)g(\mathbf{p}).
\]
Subtracting this inequality from \eqref{eq:tangent} proves \eqref{eq:critical}.
\end{proof}

Apply \eqref{eq:tangent} first with $\mathbf{p}=\ee_i$ for each $i$ and then with $\mathbf{p}=\uu$. Since $q_1(\ee_i)\ge\theta$ and $q_1(\uu)\ge1$, we have
\begin{equation}\label{eq:degrees}
 \avd_{\min}(G_0)\ge d_*|G_0|^{\delta\theta}\qquad\text{and}\qquad \prod_{i=1}^r \avd_i(G_0)\ge d_*^r |G_0|^{r\delta}.
\end{equation}
The product in \eqref{eq:degrees} controls the number of edges reached after the first $r-1$ steps. The minimum determines how many edges we need for \eqref{eq:coverage}. Since $|G_0|\ge\avd_{\min}(G_0)\ge d_*\ge c_*^{1-\delta}$, we can make $d_*$, $\avd_{\min}(G_0)$ and $\lambda$ arbitrarily large by increasing $c_*$.

For a jump from type $i$ to type $j\ne i$, define its weight $b_{ij}$ and the function $f$ by
\[
 b_{ij}=\begin{cases}
  1 & \text{if }a=0,\\
  1+p_i^*-p_j^* & \text{if }a=1/(2\gamma),
 \end{cases}
 \qquad
 f(\xi)=\begin{cases}
  1 & \text{if }a=0,\\
  \gamma(1+\xi) & \text{if }a=1/(2\gamma).
 \end{cases}
\]
Relabel the parts so that $p_r^*=\max_i p_i^*$, permuting the coordinates of $\mathbf{p}^*$ accordingly. This merely permutes the numbers $|\partial_i(S)|$ for each nonempty $S\subseteq G$, so $\varphi(S)$ is unchanged and $\mathbf{p}^*$ still minimizes $\varphi_{G_0}$. All types and ordered shadows below refer to this ordering. In the weighted case, any sequence of $s$ jumps from type $r$ to type $j$ has total weight $s+p_r^*-p_j^*\ge s$. In the unweighted case the total weight is $s$.

The next claim relates the weights $b_{ij}$ to the lower bound in Claim~\ref{cl:critical}.

\begin{claim}\label{cl:cost}
For every $i\in[r]$, $\mathbf{p}\in\Delta_{r-1}$ and $0\le\xi\le1$, we have
\[
 \frac{\xi}{f(\xi)}\sum_{j\ne i}p_j b_{ij}\le q_\xi(\mathbf{p}).
\]
\end{claim}
\begin{proof}
The case $\xi=0$ is immediate. If $a=0$, the left-hand side is $\xi(1-p_i)\le\xi=q_\xi(\mathbf{p})$. We may therefore assume that $\xi>0$ and $a=1/(2\gamma)$. Note that $\sum_{j\ne i}p_j b_{ij}=1-p_i+p_i^*-\mathbf{p}\cdot\mathbf{p}^*$ and $\norm{\mathbf{p}-\uu}^2=\norm{\mathbf{p}}^2-1/r$. Completing the square, we find that
\[
 2\bigg(\frac{f(\xi)}{\xi}q_\xi(\mathbf{p})-\sum_{j\ne i}p_j b_{ij}\bigg)
 =\xi(1-\norm{\mathbf{p}}^2)+\norm{\mathbf{p}^*-\uu}^2
+\frac1\xi\norm{\mathbf{p}^*-\mathbf{p}-\xi(\ee_i-\uu)}^2.
\]
The right-hand side is nonnegative since $\norm{\mathbf{p}}^2\le(\sum_j p_j)^2=1$.
\end{proof}

Fix a nonempty $H\subseteq G_0$ satisfying \eqref{eq:regular} and a shadow $\mathbf{x}\in\partial_1(H)$. For a type sequence $\sigma$ from $1$ to $i$, let $\cR(\sigma)$ consist of all shadows reachable from $\mathbf{x}$ along $\sigma$ in $H$. We estimate $\mu_i(\cR(\sigma))$ by counting the edges in
\[
 S(\sigma)=\{e\in H:\partial_i(e)\in\cR(\sigma)\}.
\]
Since $|S(\sigma)|\le |G_0|\mu_i(\cR(\sigma))$, it suffices to find $\sigma$ with $m$ jumps and $|S(\sigma)|\ge\beta|G_0|/\avd_{\min}(G_0)$. For $j\ne i$, let $\sigma j$ denote the sequence formed by appending $j$ to $\sigma$. By \eqref{eq:degrees}, we may choose $c_*$ large enough that $\rho\avd_{\min}(G_0)>2r^2k$.

\begin{lemma}\label{lem:jump}
Let $\sigma$ be a type sequence from $1$ to $i$ with fewer than $m$ jumps, and suppose that $t=|S(\sigma)|>0$. Let $\xi=\log(|G_0|/t)/\lambda$ and $t_j=|S(\sigma j)|$ for $j\ne i$. Then some $j\ne i$ satisfies $t_j>0$ and
\begin{equation}\label{eq:step}
 \log\frac{t_j}{t}\ge\frac{\delta \lambda\xi}{f(\xi)}b_{ij}-O(1).
\end{equation}
\end{lemma}

\begin{proof}
Let $t_i=t$, $\cR_i=\cR(\sigma)$ and $\cR_j=\cR(\sigma j)$ for $j\ne i$. For each $j\in[r]$, we have $t_j=\sum_{\mathbf{z}\in\cR_j}d_H(\mathbf{z})$. Hence \eqref{eq:regular} implies
\begin{equation}\label{eq:shadow-count}
 |\cR_j|\le\frac{t_j}{\rho\avd_j(G_0)}.
\end{equation}
Call an edge $e\in S(\sigma)$ \emph{good} if $\partial_j(e)\in\cR_j$ for every $j\in[r]$. For each other edge $e\in S(\sigma)$, let $h$ be the least integer in $[r-1]$ such that $\partial_{i+h}(e)\notin\cR_{i+h}$. Charge $e$ to the preceding shadow $\partial_j(e)\in\cR_j$, where $j=i+h-1$.

We claim that each $\mathbf{z}\in\cR_j$ receives at most $rk$ charges. Fix one witness for $\mathbf{z}$, along $\sigma$ if $j=i$ and along $\sigma j$ otherwise. If $e$ is charged to $\mathbf{z}$, then $j$ determines $h$, since $j\equiv i+h-1\pmod r$ and $1\le h\le r-1$. The path in the fixed witness has length $\ell(\sigma)+h-1$. If $v_j(e)$ were not on this path, one step along $e$ would extend it to a path of length $\ell(\sigma)+h$ ending at $\partial_{i+h}(e)$.

For the jump sequence we need not use the fixed witness. Since $e\in S(\sigma)$, we can follow jumps along $\sigma$ from $\mathbf{x}$ to $\partial_i(e)$ and then jump along $e$ directly to $\partial_{i+h}(e)$. Together with the extended path this would show that $\partial_{i+h}(e)\in\cR_{i+h}$, a contradiction. Hence $v_j(e)$ lies on the fixed path. This leaves at most $(r-1)(m+1)\le rk$ choices for $v_j(e)$, each of which determines $e$ together with $\mathbf{z}$.

At most $rk|\cR_i|\le rkt/(\rho\avd_i(G_0))\le t/2$ edges are charged to shadows of type $i$. Every other edge of $S(\sigma)$ has its shadow of type $i+1$ in $\cR_{i+1}$, so $t_{i+1}\ge t/2$.

We first prove the following averaged version of \eqref{eq:step}. There is a probability vector $\mathbf{p}\in\Delta_{r-1}$ such that
\begin{equation}\label{eq:average}
 \sum_{j\ne i}p_j\log\frac{t_j}{t}\ge\delta \lambda q_\xi(\mathbf{p})-O(1),
\end{equation}
where $p_j=0$ whenever $t_j=0$. We omit terms of weight zero throughout.

Let $S$ be the set of good edges. If $|S|<t/2$, then more than $t/2$ edges are charged. Since each shadow receives at most $rk$ charges, some type $j$ satisfies $|\cR_j|\ge t/(2r^2k)$. Necessarily $j\ne i$, since \eqref{eq:shadow-count} implies $|\cR_i|\le t/(\rho\avd_i(G_0))<t/(2r^2k)$. Taking $\mathbf{p}=\ee_j$, we have
\[
 \log\frac{t_j}{t}\ge\log\frac{\rho\avd_j(G_0)}{2r^2k}
 \ge\delta \lambda q_\xi(\ee_j)-O(1)
\]
by \eqref{eq:shadow-count}, \eqref{eq:tangent} and $q_1(\ee_j)\ge q_\xi(\ee_j)$.

Now suppose that $|S|\ge t/2$. For every $j\in[r]$, we have $\partial_j(S)\subseteq\cR_j$ and hence $t_j\ge |S|\ge t/2>0$. By \eqref{eq:shadow-count},
\[
 \frac{\avd_j(G_0)}{\avd_j(S)}=\frac{\avd_j(G_0)|\partial_j(S)|}{|S|}\le\frac{2t_j}{\rho t}.
\]
Let $\mathbf{p}$ minimize $\varphi_S$ on $\Delta_{r-1}$. Take logarithms in the last inequality and sum over $j$ with weights $p_j$. Since $|S|\le t=|G_0|^{1-\xi}$ and $t_i=t$, \eqref{eq:critical} implies \eqref{eq:average}.

We now pass from the average to a single type. By Claim~\ref{cl:cost} and \eqref{eq:average},
\[
 \sum_{j\ne i}p_j\left(\log\frac{t_j}{t}-\frac{\delta\lambda\xi}{f(\xi)}b_{ij}\right)\ge -O(1).
\]
If $1-p_i\ge\delta\theta/2$, we divide by $1-p_i$. The error term is still $O(1)$, so some $j\ne i$ with $p_j>0$ satisfies \eqref{eq:step}.

It remains to consider $1-p_i<\delta\theta/2$. In this case \eqref{eq:average} forces $t$ to be a positive proportion of $|G_0|$. Indeed, since $t_j\le |G_0|$ and $q_\xi(\mathbf{p})\ge\theta\xi$, we have
\[
 \delta\theta\lambda\xi-O(1)\le (1-p_i)\lambda\xi\le \tfrac12\delta\theta\lambda\xi.
\]
Thus $\lambda\xi=O(1)$. We can now take $j=i+1$ in \eqref{eq:step}, since $t_{i+1}\ge t/2$, $b_{i,i+1}\le2$ and $f(\xi)\ge\gamma$.
\end{proof}

\begin{proof}[Proof of Lemma~\ref{lem:expand}]
Fix $H$ and $\mathbf{x}$ as above. We first count tight paths of length $r-1$ starting at $\mathbf{x}$. At step $i\in[r-1]$, there are at least $\rho\avd_i(G_0)$ choices for the entering vertex in $V_i$ by \eqref{eq:regular}. The preceding steps have added vertices only in $V_1,\ldots,V_{i-1}$, and $\mathbf{x}$ contains at most one vertex of $V_i$. Thus at most one choice repeats a vertex, leaving at least $\rho\avd_i(G_0)/2$ choices. These steps are also jumps along $\sigma_0=(1,2,\ldots,r)$, so the terminal shadow belongs to $\cR(\sigma_0)$. It lists the $r-1$ new vertices in order and hence determines the path. Each such shadow lies in at least $\rho\avd_r(G_0)$ edges of $H$. By \eqref{eq:degrees},
\[
 |S(\sigma_0)|\ge(\rho/2)^r\prod_{i=1}^r \avd_i(G_0)\ge (\rho d_*/2)^r |G_0|^{r\delta}\ge |G_0|^{r\delta},
\]
provided that $c_*$ is sufficiently large.

Starting with $\sigma_0$, apply Lemma~\ref{lem:jump} successively $s$ times. Let $\sigma_b$ be the sequence after $b$ further jumps. Since $|S(\sigma_b)|>0$ at each stage, we may define $\xi_b$ by $|S(\sigma_b)|=|G_0|^{1-\xi_b}$. We have just shown that $\xi_0\le1-r\delta=\alpha$. In view of $\avd_{\min}(G_0)\ge d_*|G_0|^{\delta\theta}$, it suffices to prove that
\[
 \xi_s\le\delta\theta+O(1/\lambda).
\]
If $s=0$, then \eqref{eq:plain} reduces to $\alpha\le\delta$ and \eqref{eq:weighted} reduces to $\alpha\le\delta/2$, since $u\mapsto\log u+u$ is strictly increasing on $(0,\infty)$. In either case $\xi_0\le\alpha\le\delta\theta$.

Suppose now that $s\ge1$. If $\sigma_b$ ends at type $i$ and $\sigma_{b+1}$ is formed by appending type $j$, then \eqref{eq:step} becomes
\[
 \xi_{b+1}\le \xi_b-\frac{\delta \xi_b}{f(\xi_b)}b_{ij}+O(1/\lambda).
\]
In the unweighted case, $b_{ij}=f(\xi_b)=1$ and $\theta=1$. Iterating this inequality and applying \eqref{eq:plain}, we find that $\xi_s\le\alpha(1-\delta)^s+O(1/\lambda)\le\delta+O(1/\lambda)$.

In the weighted case, $\theta=1/2$. Since $b_{ij}\ge0$, we have $\xi_{b+1}\le\xi_b+O(1/\lambda)$. Since $s$ is bounded in terms of $k$, it follows that if $\xi_b\le\delta/2$ for some $0\le b\le s$, then $\xi_s\le\delta/2+O(1/\lambda)$. We may therefore assume that $\xi_b>\delta/2$ for every $b$.

To cancel the factor $\xi_b/f(\xi_b)$ in the recurrence, consider the concave function $\psi(\xi)=\gamma(\log\xi+\xi)$. Its derivative $\psi'(\xi)=f(\xi)/\xi$ is bounded on $[\delta/2,1]$. By concavity,
\[
 \psi(\xi_b)-\psi(\xi_{b+1})\ge (\xi_b-\xi_{b+1})\frac{f(\xi_b)}{\xi_b}
 \ge\delta b_{ij}-O(1/\lambda).
\]
Since $\sigma_0$ ends at type $r$ and $p_r^*=\max_i p_i^*$, the next $s$ jumps have total weight at least $s$. Summing over these jumps and using $\xi_0\le\alpha$, we deduce that
\[
 \psi(\xi_s)\le\psi(\alpha)-s\delta+O(1/\lambda)\le\psi(\delta/2)+O(1/\lambda),
\]
where the last inequality follows from \eqref{eq:weighted}. Since $\psi'(\xi)\ge\gamma$, it follows that $\xi_s\le\delta/2+O(1/\lambda)$.

In all cases, $\xi_s\le\delta\theta+O(1/\lambda)$. Let $j$ be the last type of $\sigma_s$. By \eqref{eq:degrees},
\[
 \mu_j(\cR(\sigma_s))\ge\frac{|S(\sigma_s)|}{|G_0|}
 =\exp(-\lambda\xi_s)\ge |G_0|^{-\delta\theta}\exp(-O(1))\ge\frac{d_*}{\avd_{\min}(G_0)}\exp(-O(1)).
\]
The implicit constant is independent of $c_*$, $H$ and $\mathbf{x}$. Since $\avd_{\min}(G_0)\ge d_*\ge c_*^{1-\delta}$, choosing $c_*$ sufficiently large ensures that $\avd_{\min}(G_0)\ge d_0$ and $\mu_j(\cR(\sigma_s))\ge\beta/\avd_{\min}(G_0)$. The sequence $\sigma_s$ has exactly $m$ jumps, as required.
\end{proof}

\section{Joining tight paths}\label{sec:join}

The next lemma shows how the expansion property forces a tight cycle of the prescribed length.

\begin{lemma}[Joining lemma]\label{lem:join}
Let $r\ge3$, $k\ge2r-2$ and $m=\lfloor k/2\rfloor$. There exist constants $d_0,\beta>0$ and $0<\rho\le1$, depending only on $r$ and $k$, such that every nonempty $r$-partite $r$-uniform hypergraph $G_0$ with $\avd_{\min}(G_0)\ge d_0$ and the $(m,\beta,\rho)$-expansion property contains a copy of $C_{rk}^{(r)}$.
\end{lemma}

In the next two lemmas, let $r,k$ and $m$ be as in Lemma~\ref{lem:join}. Let $d_0,\beta>0$ and $0<\rho\le1$, and suppose that $G_0$ is a nonempty $r$-partite $r$-uniform hypergraph with $\avd_{\min}(G_0)\ge d_0$ and the $(m,\beta,\rho)$-expansion property. We shall specify $d_0,\beta$ and $\rho$ in the proof of Lemma~\ref{lem:join}.

For $U\subseteq G_0$, let $\cW(U)$ consist of all witnesses in $U$ that start at a shadow of type $1$ and use $m$ jumps. For $p\in\cW(U)$, let $I(p)$ and $Z(p)$ be its initial and terminal shadows, respectively, and let $e_b(p)$ be the edge of its $b$th jump.

For a measure $P$ on the finite set $\cW(U)$, let $P(p)=P(\{p\})$ denote the mass of a single witness $p$. The mass of an event is the sum of the masses of its witnesses. For example,
\[
 P(e_b=e)=\sum_{\substack{p\in\cW(U)\\ e_b(p)=e}}P(p).
\]
Similarly, $P(I=\mathbf{x},Z=\mathbf{z})$ is the total mass of the witnesses from $\mathbf{x}$ to $\mathbf{z}$. Let $\|P\|=\sum_{p\in\cW(U)}P(p)$ denote the total mass of $P$. We call $P$ a subprobability measure if $\|P\|\le1$ and a probability measure if $\|P\|=1$.

We need a measure that assigns little mass to any edge at a specified jump and to any pair of ends. The next lemma allows us to restrict the witnesses to any dense subhypergraph of $G_0$.

\begin{lemma}\label{lem:weights}
Let $0<\eta\le1$, $0<\tau<1$ and $\kappa=4m/\eta$. If $\rho\le\eta/(4r)$ and $\beta\ge2\kappa/\tau$, then for every $U\subseteq G_0$ with $|U|\ge\eta |G_0|$ there is a probability measure $P_0$ on $\cW(U)$ such that
\begin{align}
 P_0(e_b=e)&\le \kappa/|G_0|,\label{eq:edge}\\
 P_0(I=\mathbf{x},Z=\mathbf{z})&\le\tau\avd_{\min}(G_0)\,\mu_1(\mathbf{x})\mu_j(\mathbf{z})\label{eq:ends}
\end{align}
for all $b\in[m]$, $e\in G_0$, $j\in[r]$, $\mathbf{x}\in\partial_1(G_0)$ and $\mathbf{z}\in\partial_j(G_0)$.
\end{lemma}

\begin{proof}
Choose a subprobability measure $P_0$ of maximum mass on $\cW(U)$ subject to \eqref{eq:edge} and \eqref{eq:ends}. The feasible set is compact and contains the zero measure. Since the first and last jump edges contain the initial and terminal shadows, respectively, summing \eqref{eq:edge} over their possible choices in $U$ yields
\begin{equation}\label{eq:marg}
 P_0(I=\mathbf{x})\le\frac{\kappa d_U(\mathbf{x})}{|G_0|}\le\kappa\mu_1(\mathbf{x}),\qquad
 P_0(Z=\mathbf{z})\le\frac{\kappa d_U(\mathbf{z})}{|G_0|}\le\kappa\mu_j(\mathbf{z}).
\end{equation}

Suppose that $\|P_0\|<1$. Delete each edge of $U$ for which equality holds in \eqref{eq:edge} for some $b$. There are at most $|G_0|/\kappa$ such edges for each $b$, hence at most $m|G_0|/\kappa=\eta|G_0|/4$ in total. Next, whenever a shadow of type $i$ has positive degree less than $\rho\avd_i(G_0)$, delete all remaining edges containing it. Each shadow is used at most once, so this removes at most
\[
 \rho\sum_{i=1}^r \avd_i(G_0)|\partial_i(G_0)|=\rho r|G_0|\le\eta |G_0|/4
\]
further edges. Thus the remaining hypergraph $H$ satisfies \eqref{eq:regular} and has at least $\eta|G_0|/2$ edges.

\begin{samepage}
Fix $\mathbf{x}\in\partial_1(H)$ and choose $\sigma$ and $\cR$ as in \eqref{eq:coverage}. Let $j$ be the last type of $\sigma$. For each $\mathbf{z}\in\cR$, choose a witness $p$ in $H$ from $\mathbf{x}$ to $\mathbf{z}$. Since each jump edge of $p$ survived the first deletion, $P_0(e_b=e_b(p))<\kappa/|G_0|$ for every $b$. If \eqref{eq:ends} were also strict for $(\mathbf{x},\mathbf{z})$, we could increase $P_0(p)$ slightly, contrary to maximality. Summing the resulting equalities over $\mathbf{z}\in\cR$ and using \eqref{eq:marg} and \eqref{eq:coverage}, we find that
\[
 \kappa\mu_1(\mathbf{x})\ge P_0(I=\mathbf{x},Z\in\cR)
 =\tau\avd_{\min}(G_0)\,\mu_1(\mathbf{x})\mu_j(\cR)
 \ge\tau\beta\mu_1(\mathbf{x}).
\]
Since $\mu_1(\mathbf{x})>0$, this contradicts $\tau\beta\ge2\kappa$.
\end{samepage}
\end{proof}

The bound \eqref{eq:coverage} alone does not force two reachable sets to intersect. We apply Lemma~\ref{lem:weights} to nested subhypergraphs so that all shadows of a chosen type in the next round already occur as terminal shadows in the current round. A coloring separates the paths outside their common terminal shadow.

\begin{lemma}\label{lem:colour}
There are constants $c,\kappa_*>0$, depending only on $r$ and $k$, with the following property. Fix $0<\tau<1$. If $d_0$ and $\beta$ are sufficiently large and $\rho>0$ is sufficiently small in terms of $r,k,\tau$, then there are two type sequences $\sigma$ and $\omega$ ending at the same type $j$ and two subprobability measures $P,Q$ on $\cW(G_0)$ such that
\begin{enumerate}
\setlength{\itemsep}{2pt}
\item $\|P\|,\|Q\|\ge c$, and both $P$ and $Q$ satisfy \eqref{eq:edge} and \eqref{eq:ends} in place of $P_0$ with $\kappa=\kappa_*$;
\item $P$ and $Q$ are supported on witnesses along $\sigma$ and $\omega$, respectively;
\item $P(Z=\mathbf{z})\ge c\,\mu_j(\mathbf{z})$ whenever $Q(Z=\mathbf{z})>0$;
\item there is a red-blue coloring of $V(G_0)$ such that the path of every witness in the support of $P$ is red outside its terminal shadow and the path of every witness in the support of $Q$ is entirely blue.
\end{enumerate}
\end{lemma}

\begin{proof}
In each round we start with $U\subseteq G_0$ of size at least $\eta|G_0|$, where $0<\eta\le1$. We select witnesses along one type sequence ending at some type $j$, a red-blue coloring and a set $U'\subseteq U$ of blue edges for the next round. Each $\mathbf{z}\in\partial_j(U')$ must carry terminal mass at least $c\,\mu_j(\mathbf{z})$ in the current round.

Let $\kappa=4m/\eta$ and choose $P_0$ by Lemma~\ref{lem:weights}. There are exactly $(r-1)^m$ possible type sequences for $m$ jumps starting at type $1$. Choose one of mass at least $(r-1)^{-m}$ and let $j$ be its last type. Retain only the witnesses along this sequence, without renormalizing.

For a retained witness $p$ ending at $\mathbf{z}$, we need an edge containing $\mathbf{z}$ but otherwise disjoint from the path of $p$. The last jump edge of $p$ need not have this property. We therefore divide $P_0(p)$ equally among all $d_U(\mathbf{z})$ pairs $(p,e)$ with $e\in U$ and $\partial_j(e)=\mathbf{z}$. For each fixed $e$, the total weight of these pairs is at most $P_0(Z=\mathbf{z})/d_U(\mathbf{z})\le\kappa/|G_0|$ by \eqref{eq:marg}.

Discard $(p,e)$ if $v_j(e)$ lies on the path of $p$. This excludes at most $(r-1)(m+1)\le rk$ pairs for each $p$. By \eqref{eq:marg}, their total weight is at most
\[
 \sum_{\mathbf{z}\in\partial_j(U)}\frac{rk}{d_U(\mathbf{z})}P_0(Z=\mathbf{z})
 \le\frac{rk\kappa|\partial_j(U)|}{|G_0|}\le\frac{rk\kappa}{\avd_{\min}(G_0)}.
\]
Color the vertices independently red or blue with equal probability. Keep $(p,e)$ if $e$ is blue and the path of $p$ is red outside $\partial_j(e)$. As $v_j(e)$ is not on the path, these conditions prescribe the colors of at most $rk+1$ vertices without conflict. The expected surviving weight is at least
\[
 2^{-rk-1}\left((r-1)^{-m}-\frac{rk\kappa}{\avd_{\min}(G_0)}\right)\ge 2c,
\]
where $c=2^{-rk-3}(r-1)^{-m}$ and $d_0$ is sufficiently large in terms of $r,k,\eta$.

Fix a coloring for which the surviving pairs have total weight at least $2c$. Discard all pairs ending at a shadow $\mathbf{z}$ if their combined weight is less than $c\,\mu_j(\mathbf{z})$. Since $\mu_j$ is a probability measure, the discarded weight is at most $c$. Assign to each $p$ the sum of the remaining weights of the pairs $(p,e)$. The resulting measure has mass at least $c$ and is dominated by $P_0$, so it still satisfies \eqref{eq:edge} and \eqref{eq:ends}.

Let $U'$ consist of all $e\in U$ for which some pair $(p,e)$ still has positive weight. For each $e\in U'$, the pairs $(p,e)$ have total weight at most $\kappa/|G_0|$, so $|U'|\ge c|G_0|/\kappa$. Every edge of $U'$ is blue, and each $\mathbf{z}\in\partial_j(U')$ carries terminal mass at least $c\,\mu_j(\mathbf{z})$.

Starting with $U=G_0$ and $\eta=1$, perform $r+1$ rounds, each with a new coloring. After each round replace $U$ by $U'$ and $\eta$ by $c\eta/(4m)$. The maximum $\kappa_*$ of the values $4m/\eta$ depends only on $r,k$. Choose $d_0,\beta,\rho$ so that Lemma~\ref{lem:weights} and the estimates above apply in every round.

Two rounds have type sequences ending at the same type $j$. Let $P$ and $Q$ be their measures in chronological order, extended by zero to $\cW(G_0)$. Properties~1 and~2 hold by construction. In the coloring of the earlier round, every witness in the support of $Q$ uses only edges of the blue subhypergraph $U'$ from that round, by nesting. Its terminal shadow lies in $\partial_j(U')$ and its path is blue. This proves properties~3 and~4, since each path in the support of $P$ is red outside its terminal shadow.
\end{proof}

We now pair witnesses that share a terminal shadow. The distribution of their initial shadows will allow us to couple two walks constructed separately.

\begin{proof}[Proof of Lemma~\ref{lem:join}]
Let $c,\kappa_*$ be as in Lemma~\ref{lem:colour}, and let $\kappa_0=\kappa_*/c^2$. Choose $0<\tau<1$ so that $4(rk)^2\kappa_0\tau<1$, and then choose $d_0,\beta,\rho$ as in that lemma. All these constants depend only on $r$ and $k$.

Take $P,Q,\sigma,\omega$ and $j$ from Lemma~\ref{lem:colour}. Assign weight $P(p)Q(q)/\mu_j(\mathbf{z})$ to each pair with $Z(p)=Z(q)=\mathbf{z}\in\partial_j(G_0)$ and zero to all other pairs. By properties~1 and~3, the total weight is
\[
 \sum_{\mathbf{z}\in\partial_j(G_0)}
 \frac{P(Z=\mathbf{z})Q(Z=\mathbf{z})}{\mu_j(\mathbf{z})}
 \ge c\|Q\|\ge c^2.
\]
Normalize these weights to form a probability measure $\nu$ on pairs of witnesses. For $Z(p)=Z(q)=\mathbf{z}\in\partial_j(G_0)$, we have
\begin{equation}\label{eq:pair}
 \nu(p,q)\le\frac{P(p)Q(q)}{c^2\mu_j(\mathbf{z})}.
\end{equation}
For a pair $(p,q)$ with law $\nu$, let $X=I(p)$ and $Y=I(q)$, and denote the joint law of $(X,Y)$ by $\Lambda$.

We first bound the joint law of $X$ and the edge used at jump $b$ of $q$. For all $b\in[m]$, $\mathbf{x}\in\partial_1(G_0)$ and $e\in G_0$, we claim that
\begin{equation}\label{eq:kappa}
 \nu(X=\mathbf{x},e_b(q)=e)\le\frac{\kappa_0\tau\avd_{\min}(G_0)}{|G_0|}\mu_1(\mathbf{x}).
\end{equation}
Indeed, fix $q$ in the support of $Q$ with $Z(q)=\mathbf{z}$. By \eqref{eq:pair} and \eqref{eq:ends},
\[
 \sum_{p:I(p)=\mathbf{x}}\nu(p,q)
 \le\frac{P(I=\mathbf{x},Z=\mathbf{z})Q(q)}{c^2\mu_j(\mathbf{z})}
 \le\frac{\tau\avd_{\min}(G_0)}{c^2}\mu_1(\mathbf{x})Q(q).
\]
This cancellation of $\mu_j(\mathbf{z})$ explains the choice of weights in \eqref{eq:pair}. Summing over $q$ with $e_b(q)=e$ and applying \eqref{eq:edge} to $Q$ proves \eqref{eq:kappa}. Interchanging $P$ and $Q$ in this calculation, we also have $\nu(Y=\mathbf{y},e_b(p)=e)\le\kappa_0\tau\avd_{\min}(G_0)\,\mu_1(\mathbf{y})/|G_0|$.

To construct the first walk, let $Z_0=Y,Z_1,\ldots,Z_m=Z(q)$ be the successive shadows of the jump sequence of $q$ under $\nu$. Sample $p$ from the first marginal of $\nu$ and follow its tight path. Since $Z(p)=Z(q)$ under $\nu$, the initial and current shadows now have the joint law of $(X,Z_m)$.

We reverse the jumps of $q$ in distribution, without sampling $q$. We proceed in $m$ resampling stages, indexed by $b=m,m-1,\ldots,1$. Stage $b$ changes the joint law of the initial and current shadows from that of $(X,Z_b)$ to that of $(X,Z_{b-1})$.

Suppose the $b$th jump along $\omega$ goes from $i$ to $i'$, so $Z_{b-1}=\partial_i(e_b(q))$ and $Z_b=\partial_{i'}(e_b(q))$. Assume that the initial and current shadows have the joint law of $(X,\partial_t(e_b(q)))$. This holds for $t=i'$ at the start of the stage. Given shadows $\mathbf{x}$ and $\mathbf{z}'$, respectively, choose $e$ with probability
\begin{equation}\label{eq:transition}
 \nu\bigl(e_b(q)=e\mid X=\mathbf{x},\ \partial_t(e_b(q))=\mathbf{z}'\bigr)
\end{equation}
and take one step along $e$, appending $v_t(e)$. The conditioning event has positive probability at every state we visit, and $\partial_t(e)=\mathbf{z}'$ by construction. We sample anew at each step, independently of the past given the initial and current shadows. By the law of total probability, the initial shadow and the sampled edge have the joint law of $(X,e_b(q))$ under $\nu$. The new shadow is $\partial_{t+1}(e)$, so the same argument applies with $t+1$ in place of $t$.

After $h(i',i)=r-h(i,i')$ steps we reach type $i$ with the joint law of $(X,Z_{b-1})$. At the end of stage $1$ the ordered pair of ends thus has the law of $(X,Z_0)=(X,Y)$.

For the second walk, sample $q$ from the second marginal of $\nu$, follow its path and reverse the jumps of $p$ in distribution. Its ends have the law of $(Y,X)$. The lengths of the two walks sum to
\[
 \bigl(\ell(\sigma)+rm-\ell(\omega)\bigr)
 +\bigl(\ell(\omega)+rm-\ell(\sigma)\bigr)=2rm.
\]
For odd $k$, insert $r$ extra steps at the start of stage $m$ of the first walk, using \eqref{eq:transition} with $b=m$. After $a$ extra steps, $0\le a\le r$, the initial and current shadows have the joint law of $(X,\partial_{j+a}(e_m(q)))$. At $a=r$ we recover the law of $(X,Z_m)$, though the current shadow itself may have changed. Thus the law of the ends is unchanged, and in either case the lengths sum to $rk$.

To couple the walks, choose $(\mathbf{x},\mathbf{y})$ according to $\Lambda$. Given this pair, sample the walks independently, conditioning the first on ends $(\mathbf{x},\mathbf{y})$ and the second on ends $(\mathbf{y},\mathbf{x})$. Each conditioning event has probability $\Lambda(\mathbf{x},\mathbf{y})$ under the corresponding law. Averaging over the pair thus preserves the law of each entire walk. We use \eqref{eq:transition} under the marginal law of the first walk, not conditional on both ends. The initial paths may now have different terminal shadows, but the color restrictions of Lemma~\ref{lem:colour} still hold.

It remains to rule out repetitions within either walk and intersections outside the ends. Let $\Pr$ denote probability under the coupling. Fix a resampling step of the first walk, from type $t$ to type $t+1$ in stage $b$. Let $\widehat X$ be the initial shadow of the first walk and $e$ the edge sampled at this step. Since the coupling preserves the law of this walk, $(\widehat X,e)$ has the law of $(X,e_b(q))$ under $\nu$.

Fix $a\in[r]$ and let $W$ be a random set of at most $2rk$ vertices. Suppose that $W$ and $v_a(e)$ are conditionally independent given $(\widehat X,\partial_a(e))$. We claim that
\begin{equation}\label{eq:atom}
 \Pr(v_a(e)\in W)\le 2rk\kappa_0\tau.
\end{equation}
Indeed, condition on $(\widehat X,\partial_a(e))=(\mathbf{x},\mathbf{z}')$, assuming this event has positive probability. Further conditioning on $W$ does not change the law of $v_a(e)$. For each realization of $W$, at most $2rk$ edges $e'$ satisfy $\partial_a(e')=\mathbf{z}'$ and $v_a(e')\in W$, since the shadow and the missing vertex determine the edge. Averaging over $W$ and multiplying by the probability of the conditioning event, we deduce from \eqref{eq:kappa} that
\[ \Pr\bigl(v_a(e)\in W,\ \widehat X=\mathbf{x},\ \partial_a(e)=\mathbf{z}'\bigr) \le 2rk\max_{\partial_a(e')=\mathbf{z}'}\nu(X=\mathbf{x},e_b(q)=e') \le \frac{2rk\kappa_0\tau\avd_{\min}(G_0)}{|G_0|}\mu_1(\mathbf{x}).\]
Summing over $\mathbf{x}$ and $\mathbf{z}'$ proves \eqref{eq:atom}, since $\mu_1$ is a probability measure and $|\partial_a(G_0)|\le |G_0|/\avd_{\min}(G_0)$.

We apply \eqref{eq:atom} twice per resampling step. Each walk has at most $rk+r-1$ vertices, so $|W|\le2rk$ in both applications.

For the entering vertex $v_t(e)$, let $W$ be the set of vertices already visited on the first walk. Here we condition on the shadow \emph{before} the step. Under the marginal law of this walk, \eqref{eq:transition} makes $e$ independent of the past given $\widehat X$ and $\partial_t(e)$. Thus \eqref{eq:atom} with $a=t$ bounds the probability of a repetition.

For the departing vertex $v_{t+1}(e)$, let $W$ be the vertex set of the second walk. We now condition on the shadow \emph{after} the step. Let $T=(\widehat X,\partial_{t+1}(e))$, let $\widehat Y$ be the terminal shadow of the first walk and let $\mathcal F$ be the $\sigma$-algebra generated by the first walk up to and including this step. We claim that for every $U\subseteq V(G_0)$,
\[\Pr(W=U\mid\mathcal F) =\mathbb E\bigl[\Pr(W=U\mid\widehat X,\widehat Y)\mid\mathcal F\bigr] =\mathbb E\bigl[\Pr(W=U\mid\widehat X,\widehat Y)\mid T\bigr] =\Pr(W=U\mid T).\]
The first equality follows from conditional independence of the walks given their ends. For the second, the stages and types of all remaining steps are fixed, so by \eqref{eq:transition} the conditional law of $\widehat Y$ given $\mathcal F$ depends only on $T$. For the last equality, condition the first equality on $T$ and use the tower property, noting that $T$ is $\mathcal F$-measurable. Since $v_{t+1}(e)$ is $\mathcal F$-measurable, it is conditionally independent of $W$ given $T$. Thus \eqref{eq:atom} with $a=t+1$ bounds the probability that the departing vertex lies on the second walk.

The same bounds hold with the walks interchanged. There are at most $rk$ resampling steps in total, with two events to exclude at each step. By the union bound, the probability that any of these events occurs is at most $4(rk)^2\kappa_0\tau<1$.

Fix two walks for which none of these events occurs. Each is a path, since its initial segment is a path and each resampling step introduces a new vertex. For each path, list its departing vertices in order. On a path of length $\ell$ these are the first $\ell$ vertices, so the list omits precisely the terminal shadow.

Each of the $m$ resampling stages consists of at least one step. Since $m\ge r-1$, the first $r-1$ vertices to depart during resampling are precisely those of the terminal shadow of the initial path, in order. Every vertex that departs during resampling lies off the other path. All remaining vertices in the lists depart along the initial paths and are therefore red in the first list and blue in the second by Lemma~\ref{lem:colour}. Thus the lists are disjoint.

Place the two lists end to end in cyclic order. Each has length at least $m\ge r-1$. The terminal shadow omitted from each path consists of the first $r-1$ vertices of the other list, in the same order. Thus every $r$ consecutive vertices form an edge, even across the two joins. The lists contain $rk$ distinct vertices in all, so this ordering defines a copy of $C_{rk}^{(r)}$.
\end{proof}

It remains to choose $\delta$. Suppose $k\ge2r-2$ and $0<\delta<1/r$ satisfies \eqref{eq:plain} or \eqref{eq:weighted}. Choose $d_0,\beta,\rho$ as in Lemma~\ref{lem:join} and then $c_*$ as in Lemma~\ref{lem:expand}. Combining the two lemmas with the random partition argument in Section~\ref{sec:reach}, we conclude that
\begin{equation}\label{eq:result}
 \ex(n,C_{rk}^{(r)})=O\bigl(n^{(r-1)/(1-\delta)}\bigr)
\end{equation}
for every such $\delta$. For fixed $r$ and small $\delta$, the left-hand side of \eqref{eq:weighted} is $\gamma\log(1/\delta)+O(1)$ and the right-hand side is $(k/2+O(1))\delta$. Balancing the two sides suggests taking $\delta\sim 2\gamma(\log k)/k$ as $k\to\infty$.

\begin{proof}[Proof of Theorem~\ref{th:main}]
Let $t=\log k$, $x=2\gamma t/k$ and $\delta=x/(1+x)$, where $\gamma=(r-1)/r$. Then
\[
 \frac{r-1}{1-\delta}=r-1+(r-1)x=r-1+\frac{c_r\log k}{k}.
\]
If $(r-1)x\ge1$, the bound follows from $\ex(n,C_{rk}^{(r)})\le\binom nr$. We may therefore assume that $(r-1)x<1$, or equivalently, $\delta<1/r$.

\begin{samepage}
Suppose first that $k\in\{2,3\}$. Since $c_r\ge9/2$ for $r\ge4$, the inequality $c_r(\log k)/k<1$ forces $r=3$. By the random partition argument, it suffices to consider a $C_{3k}^{(3)}$-free tripartite $3$-uniform hypergraph $G_0$ on $n$ vertices with parts $V_1,V_2,V_3$. Here $G_0$ need not satisfy the expansion property. The common link of a $k$-set $\{u_1,\ldots,u_k\}\subseteq V_1$ is the bipartite graph on $V_2,V_3$ in which $vw$ is an edge if and only if $\{u_i,v,w\}\in G_0$ for all $i\in[k]$. The common link is $C_{2k}$-free, since a cycle $v_1w_1\ldots v_kw_k$ would extend to the tight cycle $v_1,w_1,u_1,\ldots,v_k,w_k,u_k$ in $G_0$.
\end{samepage}

By the theorem of Bondy and Simonovits~\cite{BS}, each common link has $O(n^{1+1/k})$ edges. There are at most $n^k$ choices of the $k$-set, and each $\mathbf{z}\in\partial_1(G_0)$ belongs to the common link of exactly $\binom{d_{G_0}(\mathbf{z})}{k}$ such sets. Since $|\partial_1(G_0)|\le n^2$ and $a^k=O(1+\binom ak)$ for every integer $a\ge0$, H\"older's inequality implies
\[
 \frac{|G_0|^k}{n^{2k-2}}\le\sum_{\mathbf{z}\in\partial_1(G_0)}d_{G_0}(\mathbf{z})^k
 =O\left(n^2+\sum_{\mathbf{z}\in\partial_1(G_0)}\binom{d_{G_0}(\mathbf{z})}{k}\right)
 =O(n^{k+1+1/k}).
\]
Hence $|G_0|=O(n^{3-(k-1)/k^2})$. This proves the required bound, since $1-(k-1)/k^2\le8\log k/(3k)$ for $k=2,3$.

Now let $k\ge4$. To apply \eqref{eq:result}, we need $k\ge2r-2$. This holds for $r=3$. For $r\ge4$, we have $\gamma t\ge(3/4)\log4>1$, so $(r-1)x<1$ implies $k>2(r-1)\gamma t>2r-2$. To check \eqref{eq:plain} or \eqref{eq:weighted}, note that $\alpha/\delta=1/x-r+1$ and $s=\lfloor k/2\rfloor-r+1\ge k/2-r+1/2$.

Suppose first that $t\ge5$. We verify \eqref{eq:weighted}. Since $k\delta/(2\gamma)=t(1-\delta)$ and $\log(1-(r-1)x)\le-(r-1)\delta$, we have
\begin{align*}
 \log\frac{2\alpha}{\delta}+\alpha-\frac{\delta}2-\frac{s\delta}{\gamma}
 &= t-\log(\gamma t)+\log(1-(r-1)x)+1-
 \left(r+\frac12+\frac{s}{\gamma}\right)\delta\\
 &\le 1-\log(\gamma t)+\delta\left(t+\frac{r-1/2}{\gamma}-2r+\frac12\right)\\
 &\le 1-\log(5\gamma)+2\gamma t(t-3/2)e^{-t}.
\end{align*}
In the last inequality we used $(r-1/2)/\gamma\le2r-2$ and $\delta\le x=2\gamma t e^{-t}$. The function $2t(t-3/2)e^{-t}$ decreases for $t\ge5$ and is at most $35e^{-5}<1/4$. The last line is therefore at most $1-\log(5\gamma)+\gamma/4$, which is decreasing on $[2/3,1]$ and equals $7/6-\log(10/3)<0$ at $\gamma=2/3$. This proves \eqref{eq:weighted}.

For $t<5$ we use \eqref{eq:plain} instead. If $k=4$, then $x\ge(\log4)/3>1/3$ and hence $\alpha/\delta=1/x-r+1<1$. Since $s\ge0$, \eqref{eq:plain} follows.

It remains to consider $k\ge5$ with $t<5$. Since $1-\delta=1/(1+x)$, inequality \eqref{eq:plain} is equivalent to $z\le0$, where $z=\log(\alpha/\delta)-s\log(1+x)$. Using $\log(1-u)\le-u-u^2/2$ for $0\le u<1$, $\log(1+x)\ge x/(1+x/2)$ and $s\ge k/2-r+1/2$, we find that
\begin{align*}
 \left(1+\frac{x}{2}\right)z
 &\le \left(1+\frac{x}{2}\right)\left(-\log x-(r-1)x-\frac{(r-1)^2x^2}{2}\right)-sx\\
 &\le (1-\gamma)t-\log(2\gamma t)+\frac x2(1-\log x)-\frac{r(r-1)}2x^2\\
 &\le \frac t3-\log\frac{4t}3+\frac x2(1-\log x)-3x^2.
\end{align*}
The second inequality uses $kx=2\gamma t$, and the third uses $r\ge3$. The function $t/3-\log(4t/3)$ is convex on $[\log 5,5]$. Since its value at each endpoint is less than $-1/5$, the same holds throughout the interval. The inequality $\log u\le u-1$ with $u=1/(6x)$ yields $\log(1/x)\le\log6+1/(6x)-1\le1+1/(6x)$, so
\[
 \frac x2(1-\log x)-3x^2\le\frac1{12}+x-3x^2\le\frac16.
\]
Consequently, $(1+x/2)z\le-1/5+1/6<0$. This proves \eqref{eq:plain} and completes the proof.
\end{proof}
\section*{Declaration of AI use}

The authors used GPT-6.3 Astra to assist with developing ideas, checking the proofs, and improving the language. The authors take full responsibility for the content of the paper.


\begin{thebibliography}{99}

\bibitem{ABCM}
P.~Allen, J.~B\"ottcher, O.~Cooley and R.~Mycroft. \href{https://doi.org/10.1016/j.jcta.2017.01.003}{Tight cycles and regular slices in dense hypergraphs}. \emph{J. Combin. Theory Ser. A} \textbf{149} (2017), 30--100.

\bibitem{BS}
J.~A.~Bondy and M.~Simonovits. \href{https://doi.org/10.1016/0095-8956(74)90052-5}{Cycles of even length in graphs}. \emph{J. Combin. Theory Ser. B} \textbf{16} (1974), 97--105.

\bibitem{BJ}
B.~Bukh and Z.~Jiang. \href{https://doi.org/10.1017/S0963548316000134}{A bound on the number of edges in graphs without an even cycle}. \emph{Combin. Probab. Comput.} \textbf{26} (2017), 1--15.

\bibitem{BJerr}
B.~Bukh and Z.~Jiang. \href{https://doi.org/10.1017/S0963548317000396}{Erratum for `A bound on the number of edges in graphs without an even cycle'}. \emph{Combin. Probab. Comput.} \textbf{26} (2017), 952--953.

\bibitem{Conlon}
D.~Conlon. \href{https://doi.org/10.1080/00029890.2021.1886845}{Extremal numbers of cycles revisited}. \emph{Amer. Math. Monthly} \textbf{128} (2021), 464--466.

\bibitem{CLS}
D.~Conlon, J.~Lee and A.~Sidorenko. \href{https://doi.org/10.1093/imrn/rnae071}{Extremal numbers and Sidorenko's conjecture}. \emph{Int. Math. Res. Not. IMRN} \textbf{2024} (2024), 10285--10297.

\bibitem{CLV}
D.~Conlon, J.~Lee and L.~Versteegen. Around the positive graph conjecture. \emph{Combin. Probab. Comput.}, to appear. \href{https://arxiv.org/abs/2404.17467}{arXiv:2404.17467}.

\bibitem{He}
Z.~He. \href{https://doi.org/10.37236/9861}{A new upper bound on extremal number of even cycles}. \emph{Electron. J. Combin.} \textbf{28} (2021), Paper No.~P2.41.

\bibitem{HM}
H.~Huang and J.~Ma. \href{https://doi.org/10.1137/18M117741X}{On tight cycles in hypergraphs}. \emph{SIAM J. Discrete Math.} \textbf{33} (2019), 230--237.

\bibitem{Janzer}
B.~Janzer. \href{https://doi.org/10.5070/C61055374}{Large hypergraphs without tight cycles}. \emph{Comb. Theory} \textbf{1} (2021), Paper No.~12.

\bibitem{Letzter}
S.~Letzter. \href{https://doi.org/10.1090/proc/16043}{Hypergraphs with no tight cycles}. \emph{Proc. Amer. Math. Soc.} \textbf{151} (2023), 455--462.

\bibitem{MPS}
D.~Mubayi, O.~Pikhurko and B.~Sudakov. \href{https://pikhurko.github.io/E/MubayiPikhurkoSudakov11aim.pdf}{Hypergraph Tur\'an problem: some open questions}. American Institute of Mathematics workshop problem list, 2011.

\bibitem{Pikhurko}
O.~Pikhurko. \href{https://doi.org/10.1090/S0002-9939-2012-11274-2}{A note on the Tur\'an function of even cycles}. \emph{Proc. Amer. Math. Soc.} \textbf{140} (2012), 3687--3692.

\bibitem{ST}
B.~Sudakov and I.~Tomon. \href{https://doi.org/10.1093/imrn/rnaa396}{The extremal number of tight cycles}. \emph{Int. Math. Res. Not. IMRN} \textbf{2022} (2022), 9663--9684.

\bibitem{Verstraete}
J.~Verstra\"ete. \href{https://doi.org/10.1017/S0963548300004478}{On arithmetic progressions of cycle lengths in graphs}. \emph{Combin. Probab. Comput.} \textbf{9} (2000), 369--373.

\bibitem{Wenger}
R.~Wenger. \href{https://doi.org/10.1016/0095-8956(91)90097-4}{Extremal graphs with no $C^4$'s, $C^6$'s, or $C^{10}$'s}. \emph{J. Combin. Theory Ser. B} \textbf{52} (1991), 113--116.

\end{thebibliography}
\end{document}